%% file: main.tex
\input{preamble}

\begin{document}

\title{Loneliness time with particular denominator}
\author{Jose Capco}
\maketitle

\authortext{forauthor}
\begin{abstract}
In this paper we investigate the lonely runner conjecture for $q\ge 3$ runners and for which the solution to loneliness is a rational time in $(0,1)$ with denominator $pq$ for a 
large prime $p$. The study was motivated by an algorithm Rosenfeld introduced recently, which sparked considerable activity and produced affirmative results for the conjecture in the case of 8 to 13 runners.
We restrict to runners with speeds that 
represent units modulo $pq$, except for the reference stationary runner with speed $0$. The main result is that, as $p$ increases, the average number of rational times in 
$(0,1)\cap \frac1{pq}\Z$, for which $j\le q-1$ runners lie within arc-length $1/q$ from the stationary runner is asymptotically equivalent to $2^j p/q^{j-1}$. If these arithmetic mean values are 
attained, the stationary runner will be lonely at a rational time with denominator $pq$. Consequently, we conjecture that for sufficiently large $p$, even if the non-stationary 
runners do not represent units modulo $pq$ but have common gcd one, then there is a time of denominator $pq$ for which the stationary runner is lonely. This also has an impact in improving the algorithms used for resolving the conjecture for 8-13 runners.
\end{abstract}

\section{Introduction}

We start by introducing the illustrious lonely runner conjecture (LRC). The premise is a circle of arclength $1$. Assume now $n$ runners start from the same point of the circle 
and run along the circle with constant and mutually distinct speeds. A runner is said to be lonely if its nearest distance to the other runners (measured along the circle arc) 
is at least $1/n$. The conjecture states that for any number of runners $n>1$ with mutually different constant speed and for any runner among these $n$-runners there exist a time for 
which this runner is lonely. The conjecture was originally formulated as a problem in Diophantine approximation in the dissertation of Jörg Wills \cite{wills}. The more popular 
formulation with the runners was due to Luis Goddyn \cite{bggst}. It is shown that this conjecture is equivalent to one in which we restrict one runner with speed $0$ and the 
other runners having integer speeds \cite{wills}. The distance cannot be improved e.g.\ if we have only two runners we see that the only lonely distance is $1/2$.

Applications attributed to this conjecture are in Diophantine approximation \cite{wills}, view-obstruction problems \cite{cusick} and in graph and matroid flows \cite{bggst}.
The conjecture is stated for any number of runners; early work focused on proving it for a fixed number of runners (in which case we say that 
LRC is proven for this number of runners) with the aim to eventually establishing it for all number of runners. Two and three runners are easy cases that can be proven as an 
exercise. The first proof for 4 runners was given in a publication by Wills and Betke in 1972 \cite{bw}. Cusick 
formulated the problem as a view-obstruction problem \cite{cusick} in 1973 and later a computer assisted proof for 5 runners was given by Cusick and Pomerance in 1984 \cite{cp}. 
The 
proof for 5 runners was improved in 1998 \cite{bggst} as a tool to solve other problems. In the beginning of 2000 a long paper was published with the proof for 6 runners by 
Bohmann, Holzmann and Kleitman. A much simpler proof was provided by Renault \cite{renault} in 2004. In 2008, Barajas and Serra \cite{bs} provided a proof for 7 runners.
In 2018, Tao \cite{tao} proved that it suffices to verify runners of speeds up to a certain bound in order to verify LRC. The following years would see a dramatic increase in 
activity 
surrounding this conjecture.  The bound in \cite{tao} is quite large and difficult to verify computationally, but this bound was improved by Malikiosis, Santos and Schymura 
\cite{mss} which was recently officially published in October 2025. 
However, the result of \cite{mss} had beein available as a preprint for about a year before the publication, and Mattheiu Rosenfeld used the improved bounds to devise a theory and 
an algorithm that proved LRC for eight, and subsequently nine, 
runners. His first result \cite{rosenfeld1} was available as a preprint in September 2025 and the second result \cite{rosenfeld2} was made public 
on December 2025. Many experts believe 
that these results are valid and I have read the preprint and verified the implementations of his algorithm (to the best of my ability I could not find any error or gaps in the 
proofs or the \verb!C++! implementation for which I successfully compiled and used). After this release of Rosenfeld, Trakulthongchai made some improvements on the algorithm and 
publicized his results that proves LRC for 9 and 10 runners in a preprint \cite{trak} at the end of November 2025. His improvements allowed him to skip many checks on the speeds 
below the bound. Further improvements were published in another preprint in April 2026 \cite{st} by Sungkawichai and 
Trakulthongchai claiming to prove LRC for 11,12 and 13 runners. Thus, in a span of roughly 6 months, researchers proved LRC for 6 additional runners, all 
using efficient computer searches over speeds within given bounds. 

Now let 
$q$ be the number of runners we want to investigate and $p$ a prime number, generally we would want 
$p\gg q$. Set $M:=pq$ and let $v_0=0$ and $v_1,\dots, v_{q-1}\in \N$ be the mutually different speeds of the non-stationary runners. Define the sets 
$$S_i := \{x \in [M] : xv_i \in (-p,p) \bmod M\} \qquad  i=1,\dots,q-1$$
where $[M]:=\{1,\dots, M\}$ and $(-p,p)$ is the set $\{-p+1,\dots, p-1\}$. Thus, the set $S_i$ also defines the set of numerators of those times in $(0,1)\cap \Q$ with 
denominator $M$ for which runner $i$ is $<1/q$ distance away from runner $0$. Naively, Rosenfeld's strategy was to examine $\bigcup_{i=1}^q S_i$ and whether the set equals 
$[M]$. If not, then the stationary runner is lonely at time $x/M$ for any 
$x\in [M]\bs\bigcup_{i=1}^q S_i$. 
We show that as $p$ increase, if the non-stationary runners' speeds are restricted to represent multiplicative units in $\Z/M$, then the average cardinality of 
$S_i\cap S_j$ (for two distinct $i,j = 1\dots,q-1$) is asymptotically equivalent to $4p/q$. More generally, as $p$ increases, we prove that the average cardinality of 
$\bigcap_{i=1}^k S_i$ is $\sim 2^{k}p/q^{k-1}$.
By exclusion-inclusion principal we show that non-stationary runner speeds $v_i$ (that represent units in $\Z/M$) for which the intersections of the $S_i$ that have cardinalities 
within a reasonable deviation from the average will satisfy the lonley runner condition. One could attain a similar result as \cite{cz} where one concludes that most runners 
are lonely but with the additional information on the time for which they are lonely. This information can improve the algorithms of \cite{rosenfeld1, rosenfeld2, trak,st}. for 
verifying the lonely runner condition of runners with non-stationary speeds within specified bounds.

\section{Rosenfeld Strategy and prime \texorpdfstring{$q$}{q}}

Before we start this section, let us clarify some notations and conditions that we consider throughout this article.

\begin{itemize}
\item For $n\in \N$ (our natural numbers starts with $1$) by $[n]$ we mean the set $\{1,\dots, n\}$.
\item If $S$ is a set, then the set of subsets of $S$ consisting of $k$ elements is denoted $\binom Sk$
\item To avoid clutter, we use the shorthand notation $\Z/n$ for a number $n\in \N$ instead of the usual $\Z/n\Z$
\item If we work in $\Z/n$ arithmetic and if $x\in \Z$ and if we believe there will be no confusion, we simply write $x$ to 
actually mean $x\bmod n$ 
\item When we use an interval of real numbers we always mean (unless stated) the integers within this real interval, or if our 
ground ring is $\Z/n$ then this is the integers 
within this interval modulo $n$.
\item We reserve the symbol $\varphi$ for the Euler's totient function (as opposed to $\phi$ which we use for other maps).
\item The number of runners will always be denoted by $q$. If we compare different runner numbers we use other symbols and specify.
\item If LRC is true for $k$-runners then we write that $\lrc(k)$ holds. 
\item As stated in introduction, we shall assume that the $0$-th runner has speed $v_0=0$ (whose loneliness we investigate) and 
the others have speeds 
$v_1,\dots, v_{q-1}\in \N$. At times we assume $v_1=1$, but this will be stated explicitly.
\item If runner $0$ is lonely at some time for non-stationary speeds $v_1,\dots, v_{q-1}$, then the speeds 
$\mbf v := \{v_1,\dots, v_{q-1}\}$ is said to satisfy the {\it LR property}. 
\item We work with an odd prime number $p\gg q$ that may vary (we examine cases as the prime number $p$ increases). We also 
define $M:=pq$.
\item We denote $G$ as the multiplicative group $(\Z/M)^*$.
\item For $i\in 1,\dots ,q-1$, we define $\phi_i: \Z/M \to \Z/M$ as the multiplication map with $v_i$ modulo $M$ i.e. $\phi_i(x) := v_ix$.
\item We define $S_i := \phi_i^{-1}(-p,p)$ for $i=1,\dots, q-1$.
\end{itemize}

A time $t\in \Q$ for which the runner $0$ is lonely is called the {\it loneliness-time} or a solution to the loneliness. 

We will first state the bounds in \cite{mss} as reformulated by Rosenfeld and Rosenfeld's strategy in \cite{rosenfeld1} that 
motivated this study. Later we will comment on the 
impact of our results to the algorithms proposed in \cite{rosenfeld1, st}.  

\begin{cor}(\cite[Cor. 3, Lemma 5]{rosenfeld1}) Suppose $\lrc(q-1)$ holds for a $q>3$, then the LR property is satisfied for 
all speeds $\mbf v \in \binom{\N}{q-1}$ such that $\gcd(v_1,\dots,v_{q-1})=1$ and 

$$ \prod_{i=1}^{q-1} v_i \ge \left(\binom{q}2^{q-2}/(q-1)\right)^{q-1}$$
\end{cor}

If we denote the right hand side of the above inequality as $B_q$, then: $\lrc(q)$ is proven if we know that $\lrc(q-1)$ is true and $\mbf v\in \binom{\N}{q-1}$ 
with common gcd one that does not satisfy the LR property (by contradiction) would satisfy $\prod_{i=1}^{q-1} v_i  > B_q$. This is exactly the idea behind Rosenfeld's algorithm. 
To this end, Rosenfeld sought to find as many prime numbers that divides $\prod_{i=1}^{q-1} v_i$ so that the product of these prime numbers would exceed $B_q$. 

\vSmall
Consider the following conditions for a speedset $\mbf v\in \binom{\N}{q-1}$:
\begin{itemize}
\item {\it GCD Condition}:\\ There exists $S\subset \mbf v$ with $|S|=q-2$ such that $\gcd(S\cup\{q\})>1$.
\item {\it Denominator Condition}:\\ The stationary runner is lonely at time $t\in \Q$ with denominator $M$.
\end{itemize}
We then have the following theorem 
\begin{theorem}\cite[Lemma 6]{rosenfeld1} 
Suppose $q\ge 4$ and $\lrc(q-1)$ holds. Furthermore assume that all $\mbf v \in \binom{[M]\bs p\Z}{q-1}$ satisfy either the gcd-condition or the denominator condition. Then 
for every $\mbf w \in \binom{\N}{q-1}$ that fails the LR property, we have $p \mid \prod_{i=1}^{q-1} w_i$
\end{theorem}

The basic idea of the algorithms in \cite{rosenfeld1,rosenfeld1,trak,st} to prove $\lrc(q)$ is to find as many prime numbers $p$ satisfying the condition of the above 
Theorem so that the product of these prime numbers exceed the bound $B_q$. Improvements to the original algorithm in \cite{rosenfeld1} were on reducing the checks for the different 
$\mbf v \in \binom{[M]}{q-1}$ and one method was to consider generalization of the above theorem for checking the LR property for loneliness-time with denominator 
that is any multiple of $p$ (see \cite{st} for details). We will revisit this topic at a later stage.

Notice that the set $S_i$ can also be described as the \emph{set of numerators of rational times with denominator $M$ for which runner $i$ is too near the stationary runner}
i.e. we can write 
$$S_i =\left\{j \in [M] \sep \left\|\frac{j v_i }{M}\right\|< \frac 1q\right\} = \left\{j \in [M] \sep jv_i \in (-p,p) \bmod M\right\}$$
where $\|x \|$ is the distance from $x\in \R$ to the nearest integer. 

\authortext{
Thus, the ratonal solutions with denominator $M$ are those $j\in [M]$ such that $j\not \in \bigcup_{i=1}^k S_i$.
}

\vSmall
As a motivation, consider the following Proposition

\begin{prop}
Suppose $q>2$, $v_1=1$ and $v_i\in G\cap [2,M)$ then $|S_i\cap S_1| \ge (2\floor{\frac{v_i-1}q}+1)\floor{\frac {2p}{v_i}}$
\end{prop}
\begin{proof}
(Arne Winterhof) An element $x\in S_i\cap S_1$ iff it can be represented by $x\in \Z$ such that 

\begin{equation}\label{interval_eqns}
\begin{aligned}
&-p < x <p \\
&kpq - p < v_ix < kpq + p
\end{aligned}
\end{equation}
for some $k\in \Z$. Since we are considering the lower bound of $|S_i\cap S_1|$, we can restrict $k$ such that it satisfies
\begin{equation}\label{easy_interval}
-pv_i \le kpq-p < v_ix <  kpq+p < pv_i 
\end{equation}
The $x$ and $k$ satisfying \eqref{easy_interval}  also satisfy \eqref{interval_eqns}.
Thus, we restrict ourselves to integers $k$ satisfying
$$|k| \le \frac{(v_i-1)p}{pq}=\frac{v_i-1}q$$
There are exactly $2\floor{\frac{v_i-1}q}+1$ such integers $k$. 

\vSmall
For a fixed $k$ the number of integers $x$ that satisfy \eqref{easy_interval} are 
$\floor{\frac {2p-1}{v_i}}$. Furthermore, since 
$q>2$, there are different $x$ for different $k$. The lower bound is obtained by multiplying the count for $k$ with $\floor{\frac {2p-1}{v_i}}$.

If $v_i>2$ then $2p$ is not divisible by $v_i$, so $\floor{\frac {2p-1}{v_i}}=\floor{\frac {2p}{v_i}}$. And thus, we get the desired lower bound in the statement.
If $v_i=2$, then our Proposition states that $|S_i \cap S_1|\ge p$. In this case we only consider $k=0$ i.e. we count $x\in (-p,p)$ such that $2x \in (-p,p)$. Since $p$ is odd, we even get an equality.
\end{proof}

\authortext{
\begin{remark}
So for each positive integer $v$ (i.e. $v_i$ in the proof) representing an element $G$ the search space are $(k,x)$ where $k\in (-(v-1)/q, (v-1)/q)$ and 
$x$ (for each such $k$) is the open interval centered at $kM/v$ with radius $p/v$. 
\end{remark}
}

The Proposition begs the question whether the cardinality $|S_i\cap S_j|$ is at least $4p/q$. One can check this is not true if for a large prime $p$, $v_1=1$ and $v_i=q-1$: the 
left multiplicand 
on the right-hand side is always $1$. But perhaps in average is roughly $4p/q$ and we will indeed prove this as $p\to \infty$. To this end, 
we will consider asymptotic equivalence as $p \to \infty$, so we will often encounter and use the following result 

\begin{lemma}\label{asymp_pq}
Let $q$ be a non-zero real number then $\lim_{p\to \infty} \floor{p/q}/p = 1/q$. Furthermore, for $n\in \N$ we have 
$$\lim_{p\to \infty} \left(\frac 1 p\floor{\frac p q}\right)^n = 1/q^n$$
\end{lemma}
\begin{proof}
$$\floor{\frac p q} = \frac p q - \left\{\frac p q\right\} $$
Since $\{x\} \in [0,1)$ for any $x\in \R$ we conclude that the limit as $p\to \infty$ is $1/q$. 
The second statement immediately follows from the first.
\end{proof} 

\begin{nota} Often when we take limit as $p\to \infty$ we encounter lower order $p$ terms which we simply write {\it l.o.t}.
\end{nota} 

Throughout, we will assume $v_1,\dots, v_{q-1} \in G$ and without loss of generality we will assume that $v_1=1$ (since otherwise by multiplying with its inverse modulo $M$,
we will arrive to the same statement). 

\begin{prop}\label{asymp_2int}
The average of $|S_i\cap S_1|$ for $v_i\in G\wo 1$ is asymptotically equal to $4p/q$ as $p$ grows. 
\end{prop}
\begin{proof}
Let $\chi$ to be the characteristic function on $(-p,p)$ and define $G^*:=G\wo 1$ then the average is $\frac 1{\phi(M)-1}\sum_{g\in G^*} |S_g\cap S_1|$. We first compute 
\begin{align*}
\sum_{g\in G^*} |S_g\cap S_1| &= \sum_{g\in G^*} \sum_{x\in S_g} \chi(x) = 
 \sum_{g\in G^*} \sum_{i\in (-p,p)} \chi(gi) \\
  &= \sum_{i\in (-p,p)} \sum_{g\in G^*} \chi(gi) = T_1 + T_2
\end{align*}               

where 
\begin{align*}
T_1 := \sum_{i\in (-p,p)\cap G} \sum_{g\in G^*} \chi(gi) \\
T_2 := \sum_{i\in (-p,p)\bs G} \sum_{g\in G^*} \chi(gi) 
\end{align*}

\vSmall
We can compute (see Lemma \ref{asymp_pq})
\begin{align*}
T_1  &= \sum_{i\in (-p,p)\cap G} \sum_{g\in G^*} \chi(gi) =\sum_{i\in (-p,p)\cap G} |\{G^*\cap (-p,p)\}| \\
&= |\{G\cap (-p,p)\}| |\{G^*\cap (-p,p)\}| = 2(p-\floor{p/q}-1)(2(p-\floor{p/q})-3)\\
& = 4p^2(1-1/q)^2 + \lot 
\end{align*}

The procedure to get $T_2$  is a bit more involved. For simplicity define an interval of integers 
$I:=[-\floor{p/q},\floor{p/q}]$. We now note that $i \in (-p,p)\bs G$, iff $i= kq$
for some $k\in I$. For a given $g\in G$ and $k \in I$ we have $\chi(kgq)=1$ iff there is an $l\in I$ such that $kgq=lq \bmod M$ iff there is an $l\in I$ such 
that $kg = l \bmod p$. Therefore if we define $\chi_p$ to be the characterstic function on $I \bmod p$, we get $\chi(kgq)=1$ iff $\chi_p(kg)=1$. We can thus 
write
$$
T_2 = \sum_{i\in (-p,p)\bs G} \sum_{g\in G^*} \chi(gi) =\sum_{k\in I} \sum_{g\in G^*} \chi_p(gk) 
$$
We have for $k\in I$ the following cases \dots

\vSmall
\underline{Case $k\ne 0$}: In this case $\chi_p(kg)=1$ iff $kg \in I\wo 0 \bmod p$. By the Chinese remainder theorem, for every $l\in I\wo 0$ there are exactly $q-1$ elements 
$g\in G$ with $kg = l\bmod p$. Thus
$$
\sum_{g\in G^*} \chi_p(gk)  = \sum_{g\in G} \chi_p(gk) - \chi_p(k) = (q-1)2\floor{p/q} - 1
$$
and so
$$\sum_{k\in I\wo 0}\sum_{g\in G^*} \chi_p(gk) = \sum_{k\in I\wo 0} \left((q-1)2\floor{p/q} - 1\right) = (q-1)4\floor{p/q}^2 - 2\floor{p/q}$$

\vSmall
\underline{Case $k=0$}:
$$\sum_{g\in G^*} \chi_p(0) = (p-1)(q-1)-1$$

\vSpace
Combining the two cases we obtain
$$T_2 = (q-1)\left(4\floor{p/q}^2+p-1\right) - (2\floor{p/q}+1) = 4p^2(q-1)/q^2 + \lot$$

\noindent Therefore
\begin{align*}
&\lim_{p\to \infty} (T_1+T_2)/(4p/q|G^*|)=\lim_{p\to \infty} (T_1+T_2)q/(4p(pq-p-q))\\
&\lim_{p\to\infty} q(4p^2(1-1/q)^2 + 4p^2(q-1)/q^2 + \lot)/(4p^2(q-1) + \lot) = 1
\end{align*}

\end{proof}

The above result generally implies that the average value $|S_i\cap S_j|$ for mutually different speeds $v_i,v_j\in G$ is 
asymptotically equal to $4p/q$. We have proved a more general statement, but for the reader’s convenience we first presented the preceding proposition, 
which is easier to follow. The proof of the general statement is shorter, as it reuses the notation and arguments as above. We state it as a theorem.

\begin{theorem}\label{j_int}
For non-stationary speeds in $[M]$ representing elements in $G$, the average of 
$|\bigcap_{i=1}^j S_i|$ for $1<j\le q-1$ is asymptotically equal to $2^{j}p/q^{j-1}$ as $p$ increases. 
\end{theorem}

\begin{proof}
Except for $T,T_1$ and $T_2$ which will be reasonably redefined, we will use the same notations as in the last proof.
As argued previously, if we restrict our count by fixing $S_1$ to be for the velocity $v_1=1$ we will arrive to the same average. So we will count less by computing
$$T:=\sum_{k\in (-p,p)} \sum_{\mbf g} \prod_{i=2}^j \chi(g_ik)$$
where $\sum_{\mbf g}$ iterates through all $\mbf g:=(g_2,\dots,g_j) \in (G^*)^{j-1}$ with mutually different $g_i$  (i.e.\ $\mbf g$ not belonging to the {\it big 
diagonal} of ${G^*}^{j-1}$) and such that $g_2<\dots <g_j$ (as representatives of $\Z/M$ in $[M]$). The average is then $T/\binom{|G^*|}{j-1}$. 

We again separate $T$ into two parts. Counting the case when $k\in G$ and the case when $k\not\in G$. The condition 
$g_2<\dots <g_j$ forces the set $\{g_2,\dots, g_j\}$ does not repeat as we iterate in $\sum_{\mbf g}$. We could however, 
ignore this condition first and the divide the result by $(j-1)!$ (the number of permutations). Thus, we get
\begin{equation}\label{eqnT}
\begin{aligned}
T_1 &:= \sum_{k\in (-p,p)\cap G} \sum_{\mbf g} \prod_{i=2}^j \chi(g_ik) \\
&=\frac{1}{(j-1)!} 2(p-\floor{p/q}-1)2(p-\floor{p/q}-3/2)\cdots 2(p-\floor{p/q}-(j+1)/2)\\
&= 2^jp^j(1-1/q)^j/(j-1)! + \lot
\end{aligned}
\end{equation}

\noindent
We now consider
$$
T_2 := \sum_{k\in (-p,p)\bs G} \sum_{\mbf g} \prod_{i=2}^j \chi(g_ik) =\sum_{k\in I} \sum_{\mbf g} 
\prod_{i=2}^j \chi_p(g_ik) 
$$
and also distinguish two cases for $k\in I$:

\vSmall
\underline{Case $k\ne 0$}: Since any $k\in I\wo 0$ is a unit modulo 
$p$ and we are already permuting through the units modulo $p$ via $\sum_{\mbf g}$, the count 
$\sum_{\mbf g} \prod_{i=2}^j \chi_p(g_ik)$
for $k=1$
and the count for any other $k\ne 0$ will be the same. We will thus assume without loss of generality that $k=1$. 
In $[1,p)$ there are $2\floor{p/q}$ integers that are in $I\wo 0 \bmod p$. In the interval $[p,2p)$ there are the same 
amount and so on. There are $q-1$ such disjoint intervals in $[0,M)$, so that after removing $g=1$ the number 
of $g\in G$ such that $\chi_p(gk)=1$ is $N:=2(q-1)\floor{p/q} -1$. Therefore for $k\ne 0$
$$\sum_{\mbf g} \prod_{i=2}^j \chi_p(g_ik) = \binom{N}{j-1} = \frac 1{(j-1)!}(2p(q-1)/q)^{j-1}+ \lot$$
and so 
$$\sum_{k\in I\wo 0}\sum_{\mbf g} \prod_{i=2}^j \chi_p(g_ik) = \frac 1{(j-1)!}(2p/q)^j(q-1)^{j-1}+ \lot$$

\underline{Case $k= 0$}: In this case 
$$\sum_{\mbf g} \prod_{i=2}^j 1 = \binom{|G^*|}{j-1} = \frac{1}{(j-1)!}p^{j-1}(q-1)^{j-1} + \lot$$ 

So for $T_2$ the highest order $p$ contribution comes from $k\ne 0$. Summing $T_1$ and $T_2$ and dividing by $\sum_{\mbf g} 1$ 
yields 
\begin{align*}
  T/\sum_{\mbf g} 1 &= (T_1+T_2)/\binom{|G^*|}{j-1} \\
  &= \frac{(j-1)!}{(p(q-1))^{j-1}}\frac{2^jp^j(1-1/q)^j + (2p/q)^j(q-1)^{j-1}}{(j-1)!} +  \lot\\
  &= p(2/q)^j(q-1+1) = 2^j p/q^{j-1} + \lot
\end{align*}

\end{proof}

\section{Composite \texorpdfstring{$q$}{q}}

Let us now assume that $q = k+1$ is a composite number. We will also prove Proposition \ref{asymp_2int} in this case 

We first state a rather straightforward lemma regarding the general totient function within an interval.

\begin{lemma}\label{partial_totient}
Let $n,x\in \N$ and define 
$$\varphi(x,n) : = \# \{ i \in \N \sep i\le x \text{ and } \gcd(i,n)=1\} $$
As $x$ increases, this number is asymptotically equivalent to $\frac{\varphi(n)}n x$
\end{lemma}
\begin{proof}
For $x>n$ there are $\floor{\frac x n}$ multiples of $n$ in $[0,x]$. Between each $n$ multiples there are exactly $\varphi(n)$ integers 
coprime to $n$. Thus, we get in total $\varphi(n) \floor{\frac x n}+\epsilon$ integers coprime to $n$, where $0\le \epsilon< n$ . The result follows if we divide by 
$\frac{\varphi(n)}n x$ and take the limit $x\to \infty$ 
\end{proof}

We will reserve and also use $\varphi$ defined in the lemma with two parameters in the upcoming results. This is an overload of notation, however we trust the additional parameter 
would not confuse the reader with the one-parametric Euler's totient function (which we will also use and which is the same as $\varphi(n,n)$).

\begin{prop}\label{q_asymp_2int}
The average of $|S_i\cap S_1|$ for $v_i\in G\wo 1$ is asymptotically equal to $4p/q$ as the prime number $p$ grows. 
\end{prop}
\begin{proof}
We follow most of the notations used in the proof of Proposition \ref{asymp_2int}. We only redefine $I:=(-p,p)$.

First we compute $T_1$ which follows the same first steps as Proposition \ref{asymp_2int} i.e.
$$T_1 = \sum_{i\in (-p,p)\cap G} \sum_{g\in G^*} \chi(gi) = |\{G\cap (-p,p)\}| |\{G^*\cap (-p,p)\}|$$
The multiplicative unit count within $(-p,p) \bmod M$ is however different from the proof of Proposition \ref{asymp_2int}, we have (by Lemma  \ref{partial_totient})
$$|\{G\cap (-p,p)\}| = 2\varphi(p-1,q) = 2p\frac{\varphi(q)}q + \lot$$
Thus $T_1 = 4p^2\frac{\varphi(q)^2}{q^2} + \lot$.

\vSmall 
We now compute 
$$T_2 = \sum_{i\in (-p,p)\bs G} \sum_{g\in G^*} \chi(gi)$$
Let us first consider the inner sum $\sum_{g\in G^*} \chi(gi)$ for a fixed $i\in (-p,p)\bs G$. We cannot use $\chi_p$ with the simplification of the inner sum as we did with 
Proposition \ref{asymp_2int}, because here an element of $i\in (-p,p)\bs G$ is not necessarily represented by a multiple of $q$. Instead we note that we can partition 
$(-p,p)\bs G$ into $A_d\cap I$ and $\{0\}$ where 
$$ A_d := \{i \in [M] \sep p\nmid i \text{ and }\gcd(i,q)=d\} \qquad \text{where } d\mid q \text{ and } d>1$$
and everything is understood up to modulo $M$ e.g.\ $M-d\in A_d\cap I$. 
Depending on $i$ in the inner sum we have

\vSmall
\underline{Case $i=0$}: The inner sum counts 
$$\sum_{g\in G^*} 1 = \#G^* = \#G - 1 = (p-1)\phi(q)-1$$

\vSmall
\underline{Case $i\ne 0$}: 
Fix $d>1$ such that $d\mid q$ and  $i\in A_d\cap I$ and consider the sum $\sum_{g\in G^*} \chi(gi)$. We have
\begin{equation}\label{comp_q_s2}
\begin{aligned}
  \sum_{g\in G^*} \chi(gi) &= \#\{g\in G^* \sep gi \in I\} = \#\bigcupd{j\in A_d\cap I} \{g\in G^* \sep gi=j\} \\
  &= \sum_{j\in A_d\cap I}\#\{g\in G^* \sep gi=j\} 
\end{aligned}
\end{equation}
There is a natural action of $G$ on $A_d$ that is transitive so that
$$\#\{g \in G \sep gi = j\} = \#\{g \in G \sep ghj = j\} = \#\{g\in G \sep gj = j\} = \# G_j$$
where $h\in G$ is any element of the group such that $hj=i$ and $G_j$ is the stabilizer of $j$. 
We can compute the cardinality of $G_j$ for any $j\in A_d$ : The orbit of $j$ is $A_d$ and there is a natural bijection between $A_d$  and the multiplicative units of
$\Z/(M/d)$. So the orbit has cardinality $\varphi(M/d)$ and by the orbit-stabilizer theorem we obtain 
$$\#G_j  = \frac{\varphi(M)}{\varphi(M/d)} =\frac{(p-1)\varphi(q)}{(p-1)\varphi(q/d)} = \frac{\varphi(q)}{\varphi(q/d)}$$
Equation \eqref{comp_q_s2} has the same summands $\#G_j$ except when $j=i$ for which we have to exclude $g=1$. 
Therefore, each such $i$ (depending on $d$) contributes 
$$\left(\sum_{j\in A_d\cap I} \frac{\varphi(q)}{\varphi(q/d)}\right) - 1 = \#(A_d\cap I) \frac{\varphi(q)}{\varphi(q/d)} - 1$$
to $T_2$

\vSpace
Combining the two cases we have 
$$T_2 = (p-1)\phi(q)-1+\sum_{d\mid q,\, d>1}\sum_{i\in A_d\cap I} \left(\#(A_d\cap I) \frac{\varphi(q)}{\varphi(q/d)} - 1\right)$$
Clearly the inner sum for the contributions of $i\ne 0$ is not dependent on the choice of $i\in A_d\cap I$ so that we have 
\begin{equation}\label{sumd}
T_2 = (p-1)\phi(q)-1+\sum_{d\mid q,\, d>1} \left(\#(A_d\cap I)^2 \frac{\varphi(q)}{\varphi(q/d)} - \#(A_d\cap I)\right)
\end{equation}

The quantity $\#(A_d\cap I)$ also counts the units in $\Z/(q/d)$ within the interval $I/d=(-p/d,p/d)$. This is just (see Lemma \ref{partial_totient})
$$2\varphi(p/d,q/d) = 2\frac{\varphi(q/d)}{q/d} p/d + \lot = 2\frac{p\varphi(q/d)}q + \lot$$
So $T_2$ is quadratic in $p$ i.e.\ only the first term of the in the summation in \eqref{sumd} is significant. We can therefore write
$$
  T_2 = \sum_{d\mid q,\, d>1} \left(2\frac{p\varphi(q/d)}q\right)^2 \frac{\varphi(q)}{\varphi(q/d)} + \lot = 
  \sum_{d\mid q,\, d>1} 4\frac{p^2}{q^2} \varphi(q)\varphi(q/d) + \lot
$$
But the summatory function of the totient function is the identity so that
$\sum_{d\mid q,\, d>1} \varphi(q/d)$ also counts the number of non-units in $\Z/q$ i.e.
$$\sum_{d\mid q,\, d>1} \varphi(q/d) = q-\varphi(q)$$
Therefore $T_2 = 4\frac{p^2}{q^2} \varphi(q)(q-\varphi(q)) + \lot$, so that if we sum with $T_1$ we get
$$T_1+T_2 = 4\frac{p^2}{q} \varphi(q) + \lot$$
The average is $(T_1+T_2)/(\varphi(M)-1)$ but $\varphi(M)=\varphi(q)(p-1) = \phi(q)p + \lot$, therefore the average is indeed asymptotically equivalent to 
$4\frac{p}{q}$.
\end{proof}

It will not be surprising that Theorem \ref{j_int} also holds for composite $q$

\begin{theorem}
For non-zero speeds in $[M]$ representing elements in $G$ the average value 
$|\bigcap_{i=1}^j S_i|$ for $1<j\le q-1$ is asymptotically equivalent to $2^{j}p/q^{j-1}$.
\end{theorem}
\begin{proof}
We use the same notations used in the proof of Theorem \ref{j_int} and we retain $I:=(-p,p)$ (redefined) and $A_d$ used in Proposition \ref{q_asymp_2int}.

We first compute 
$$T_1 = \sum_{k\in I\cap G} \sum_{\mbf g} \prod_{i=2}^j \chi(g_ik) $$
Since $k\in G$ the inner sum just counts the number of $(j-1)$-tuples (independent of the choice of $k$) in $G^* \cap I$. Therefore the count in the inner sum is 
$$\sum_{\mbf g} \prod_{i=2}^j \chi(g_ik) = \binom{N}{j-1}$$
where  $N := \#(G^* \cap I)$. We have established in the proof of Proposition \ref{q_asymp_2int} that 
$N = 2p \frac{\varphi(q)}q + \lot$, therefore 
$$T_1 = \sum_{k\in I\cap G} \frac 1{(j-1)!}\left(2p\frac{\varphi(q)}q\right)^{j-1} + \lot  =  \frac 1{(j-1)!}\left(2p\frac{\varphi(q)}q\right)^j + \lot $$

\vSmall
Let us now compute 
$$T_2 = \sum_{k\in I\bs G} \sum_{\mbf g} \prod_{i=2}^j \chi(g_ik)$$
We again have two cases for $k$ (note that for each case we redefine $N$)

\vSmall
\underline{Case $k= 0$}: We have the following contribution to $T_2$ 
$$\sum_{\mbf g} \prod_{i=2}^j \chi(0) = \binom N{j-1}$$
where $N:=|G^*| = \phi(q)(p-1)-1$. So this contribution is of order $j-1$ in $p$ which does not affect the asymptotic value (compare with the contribution of $T_1$).

\vSmall
\underline{Case $k\ne 0$}: If we count the contributions of all such $k$, we have 
$$\sum_{d\mid q,\, d>1}\sum_{k\in A_d\cap I} \sum_{\mbf g} \prod_{i=2}^j \chi(g_ik)$$
For a fixed $k\in A_d\cap I$ the inner sum is (it is independent of the choice of $k$ in $A_d\cap I$) 
$$\sum_{\mbf g} \prod_{i=2}^j \chi(g_ik) = \binom N{j-1}$$
where $N$ is the cardinality of 
$$\{g \in G^* \sep gk \in A_d\cap I\}  =  \bigcupd{j\in A_d\cap I} \{g\in G^* \sep gk=j\}$$
We have shown in the proof of Proposition \ref{q_asymp_2int} that 
$$N=\#G_k\cdot \#(A_d\cap I)-1 = \frac{\varphi(q)}{\varphi(q/d)}\cdot 2\frac{p\varphi(q/d)}q + \lot= \frac{2p}q \varphi(q) + \lot$$ 
Therefore 
\begin{align*}
&\sum_{d\mid q,\, d>1}\sum_{k\in A_d\cap I}\sum_{\mbf g} \prod_{i=2}^j \chi(g_ik) 
= \sum_{d\mid q,\, d>1}\sum_{k\in A_d\cap I}\left(\frac{2p}q \varphi(q)\right)^{j-1}\frac 1{(j-1)!} + \lot\\
=& \sum_{d\mid q,\, d>1} \varphi(q/d) \left(\frac{2p}q\right)^j\frac {\varphi(q)^{j-1}}{(j-1)!}+\lot = 
\left(\frac{2p}q\right)^j\frac {\varphi(q)^{j-1}}{(j-1)!}(q-\varphi(q)) + \lot
\end{align*}

\vSmall
Summing all $k\ne 0$ contributions, yields a term of order $j$ with respect to $p$. 
This is the only part of $T_2$ that need be considered. Thus, 
$T_1 + T_2 = \left(\frac{2p}q\right)^j\frac {\varphi(q)^{j-1}}{(j-1)!}q + \lot$. We therefore have the desired result
$$(T_1 + T_2)/\binom{|G^*|}{j-1} = (T_1+T_2)(j-1)!/(p\varphi(q))^{j-1} + \lot = 2^{j}p/q^{j-1} + \lot$$
\end{proof}

\section{Conclusion}

\begin{none} 
In \cite{rosenfeld1} it was proven that if all $\mbf v \in \binom{[pq]}{q}$ satisfy the LR property for a sufficiently large prime number $p$ (or for sufficiently many smaller 
prime numbers $p$) then $\lrc(q+1)$ holds if $\lrc(q)$ holds. We can rule out the check for those $\mbf v\in G$ for which all the $j$-intersections ($2\le j\le q-1$) have 
cardinality equal to the mean value as discussed in the previous sections: We can prove that these $\mbf v$ satisfy the LR property. In order to do so, it suffices to prove that 
$|\bigcup_{i=1}^j S_i|< pq$. This can be done using the exclusion-inclusion principal (assuming $p$ is sufficiently large)
\comment{
We shall prove the following statement: 
If a $k$-tuple (positive) speed satisfy the property that for all $j\le k$ the cardinality of the $j$-
intersections of the 
$S_i$'s is the expected value then the $k$-tuple will satisfy the LR property. Furthermore, we can find a number $N$ such 
that for any prime $p>N$ and for each runner there exist time $t\in \Q$ for which the runner is lonely and for which the 
denominator is $(k+1)p \in \N$. 

\vSmall
Let $(v_1,\dots, v_k)$ be such a $k$-tuple, then by \cite{rosenfeld1} it suffices to show that there is an integer $N$ such that for any prime 
number $p>N$ we have $|\bigcup_{i=1}^{q-1} S_i|< pq$. We can now compute this number using the exclusion-inclusion principal
}

\begin{equation}\label{diffpq}
\begin{aligned}
|\bigcup_{i=1}^{q-1} S_i| &\sim (2p-1)(q-1) + p\sum_{i=2}^{q-1} \binom{q-1}i(-1/q)^{i-1}2^i \\
&= (2p-1)(q-1) -pq \sum_{i=0}^{q-1}\binom{q-1}i(-2/q)^i + pq - 2p(q-1) \\
&= 2pq-2p-q+1-pq\left(-\frac2q+1\right)^{q-1} - p(q-2) \\
&= pq - q +1 - pq\left(\frac{q-2}q\right)^{q-1}
\end{aligned}
\end{equation}

which is clearly strictly less than $pq$.

\end{none}

\authortext{
\begin{none}
Consider  $(v_1,\dots, v_k)$ be $k$-tuples such that $k+1=q$ is a sufficiently large prime number and such that $3p/q\le|S_1\cap S_j|<4p/q$ i.e. at 
most 
$p/q$ below the expected value, while other intersections (not involving $S_1$ or more than $2$ intersections) are within the expected value. Then 
we claim that this $k$-tuple satisfy the LR property.  

\vSmall
The property would mean that $(k-1)p/q=p(q-2)/q$ will be an extra contribution (added to) to \eqref{diffpq}. It suffices to show that for $q\ge 5$ 
we have 
$$p(q-2)/q < pq\left(\frac{q-2}q\right)^{q-1} \Leftrightarrow 1 < q\left(\frac{q-2}q\right)^{q-2}$$
But in $[5,\infty)$ the function $x\left(\frac{x-2}x\right)^{x-2}$ is an increasing function and at $5$ it achieves a value $>1$. 
\end{none}
}

\begin{none} \label{deviation}
We want to consider a reasonable deviation from the mean value for the cardinality of $j$-intersections 
$|\bigcap_{i=1}^j S_i|$ for $2\le j\le q-1$ such that LRC holds for any $\mbf v \in \binom{[M]}{q-1}$ whose $j$-intersections 
are within this deviation. 

We propose a probabilistic model such that the expected $j$-intersection size are the computed mean value we had in the previous sections. 
This suggest a natural deviation to consider. We then test experimentally whether most runners would have 
$j$-intersection 
size within the proposed deviation from the mean. Take $S_1$ as our reference, this has $2p-1 \approx 2p$ elements. A uniformly chosen element in $[M]$ lies in $S_1$ with 
probability probability $\approx 2/q$. Given the sample space $S_i$ (where $v_i\ne v_1$) we could assume 
the probability of success (i.e.\ choosing from $S_1$) is $2/q$ and propose binomial distribution so that the expected value is the number of samples multipled by the 
probability of success i.e.\ $4p/q$ in agreement to our large $p$ computation. We suppose inductively that the sample space $\bigcap_{i=2}^j S_i$ has size 
$|\bigcap_{i=2}^j S_i|\approx 2^{j-1}p/q^{j-2}$ then assuming binomial distribution would yield an expected value $|\bigcap_{i=1}^j S_i|$ of $\approx 2^jp/q^{j-1}$ which 
matches the mean value 
computed in the previous section. This supports the 
binomial model as a reasonable approximation.  Under this model, the variance of the
$j$-intersection size is the expected value multiplied by the probability of failure i.e.
$$\sigma_j^2 := 2^{j}p/q^{j-1} (1- 2/q) \qquad j=2,\dots,q-1$$

\vSmall
Let us now denote $E_j := 2^{j}p/q^{j-1}$. Consider a speed set $\mbf v$ for which the $j$-intersections are within the tolerance $E_j \pm \sigma_j$. We may assume that the $j$-
intersection has the largest contribution i.e.\ it has a size $\approx E_j + (-1)^{j+1}\sigma_j$. But because $\sigma_j$ is of order $\sqrt p$, the sum of the contributions 
from the averages values (for large $p$) will not exceed $pq\left(\frac{q-2}q\right)^{q-1}$ (see equation \ref{diffpq}).  Thus, the cardinality of $\bigcup_{i=1}^{q-1} S_i$ will not exceed $pq$ i.e. the 
LR property holds for $\mbf v$.
\end{none}

We conducted experiments to estimate the proportion of speeds $\mbf v\in \binom{G}{q-1}$ whose $j$-intersection sizes are within the tolerance band around mean 
proposed in \ref{deviation}. For instance, for $p=409$ and $q=7$ the prime number $p$ is sufficiently large so that $99.918 \%$ of all the $\mbf v\in \binom{G}{q-1}$ 
have the cardinalities of their $2$-intersections within the tolerance band and $99.215\%$ of the $3$-intersections within the tolerance. Our experiments indicate that 
this ratio increases as $p\to \infty$ .

We could find a way to improve the algorithms in \cite{rosenfeld1, st} if we could easily determine the sizes of the $j$-intersection or if there is a way to 
determine whether these intersections have sizes within the tolerance band proposed in \ref{deviation}.

From our results we conjecture a slightly stronger statement to LRC: If we assume one runner is stationary and the others have speeds that are positive integers which are all 
coprime, then there is a solution of 
loneliness time $t\in \Q$ with denominator $pq$ for any large enough prime number $p$. 

\vSmall
Furthermore, this suggests a few other approachable questions (adhering to the assumptions on the speeds). In particular there is a stationary runner and the non-stationary runners have common gcd 1.

\begin{enumerate}[wide]
\item We can prove the statement that if there are finitely many loneliness time for the stationary runner in $(0,1)$ then it is of the form $a/b \in \Q$ with $\gcd(a,b)=1$ and 
$b$ a multiple of $q$. But can we prove that there always exists a solutions for which $b=q$?
\item The canonical tight non-zero speeds $\mbf v = \{1,2,3,\dots, q-1\}$ are known to admit finite solution times in $(0,1)$. Without this hindsight, however, they are one 
of the instances that can challenge the algorithms of \cite{rosenfeld1, trak}. For instance $|S_1\cap S_{q-1}|$ is much smaller than $4p/q$ for any $p\gg q$. In \cite{st} it was 
proved that, if $q$ 
is prime and if $p$ is large, every speed set $\mbf v \in \binom{[B]}{q-1}$ with common gcd $1$ that is congruent to $\{1,2,\dots, q-1\}$ modulo $p$ will satisfy the LR 
property. One solution of these speed sets would lie in $\frac 1M \Z$. This result led to an improvement of the algorithm in \cite{rosenfeld1} for prime $q$. However, evidence 
from \cite{rosenfeld1} suggest that an analogous statement should hold when $q$ is composite. Could this result of \cite{st} be extended to nonprime $q$?
\end{enumerate}

\input{bib}
\end{document}

%% file: preamble.tex
\newcommand{\comment}[1]{}

\newif\ifforauthor

\newcount\hh
\newcount\mm
\mm=\time
\hh=\time
\divide\hh by 60
\divide\mm by 60
\multiply\mm by 60
\mm=-\mm
\advance\mm by \time
\def\hhmm{\number\hh:\ifnum\mm<10{}0\fi\number\mm}

\documentclass[a4paper]{article}

\usepackage{amssymb, amsthm,amsmath}
\numberwithin{equation}{section}
\usepackage{ifpdf, ifxetex}
\usepackage{fancyhdr}
\usepackage{enumitem}

\ifpdf
  \usepackage{graphicx}
  \usepackage{hyperref}
\else 
  \ifxetex 
    \usepackage{graphicx}
    \usepackage{hyperref}
  \else 
    \usepackage[dvipdfm]{graphicx}
    \usepackage[dvipdfm]{hyperref}
  \fi
\fi
\graphicspath{{./etc/}}
\hypersetup{
bookmarksnumbered=true,
colorlinks=true,
pdfstartview={FitH},
linkcolor=blue
}

\ifdefined\C
  \renewcommand\C{\mathbb{C}} 
\else
  \newcommand\C{\mathbb{C}}
\fi

\newcommand\N{\mathbb N}
\newcommand\Q{\mathbb Q}
\newcommand\Z{\mathbb Z}
\newcommand\R{\mathbb R}
\newcommand\lrc{\operatorname{LRC}}
\newcommand\wo[1]{\backslash\{#1\}}

\newcommand\floor[1]{\left\lfloor #1 \right\rfloor}

\newcommand\bs{\backslash}
\newcommand\sep{\,:\,}
\newcommand\mbf[1]{\mathbf{#1}}

\newcommand\lot{\text{l.o.t}}
\newcommand{\vSmall}{\vspace{3mm}\noindent}
\newcommand{\vSpace}{\vspace{5mm}\noindent}

\newcommand\bigcupd[1]{\buildrel\textstyle.\over{\displaystyle\bigcup_{#1}}}

\newcommand\authortext[1]{\ifforauthor {\color{red}#1} \fi}

\title{}
\date{}
\theoremstyle{definition} 
\newtheorem{theorem}{Theorem}[section]

\newtheorem*{nota}{Notation}
\newtheorem{remark}[theorem]{Remark}
\newtheorem{lemma}[theorem]{Lemma}
\newtheorem{cor}[theorem]{Corollary}

\newtheorem{prop}[theorem]{Proposition}

\newtheorem{none}[theorem]{}
\swapnumbers
\newcommand{\thistheoremname}{}
\newtheorem{ngenericthm}[theorem]{\thistheoremname}

\newtheorem*{genericthm}{\thistheoremname}